\documentclass[12pt, a4paper]{article}

\usepackage[margin=1in]{geometry}
\usepackage{latexsym,amsmath,amsfonts,amssymb,amsthm,enumitem}
\usepackage{mathtools}
\usepackage{url}

\numberwithin{equation}{section}
\newtheorem{theorem}{Theorem}[section]
\newtheorem{proposition}[theorem]{Proposition}
\newtheorem{lemma}[theorem]{Lemma}
\newtheorem{corollary}[theorem]{Corollary}

\theoremstyle{remark}

\newtheorem{problem}[theorem]{\bf Problem}

\newcommand{\Irr}{\operatorname{Irr}}
\newcommand{\Ind}{\operatorname{Ind}}
\newcommand{\PGL}{\operatorname{PGL}}
\newcommand{\PSL}{\operatorname{PSL}}
\newcommand{\AGL}{\operatorname{AGL}}
\newcommand{\PGammaL}{\operatorname{P\Gamma L}}
\newcommand{\qbinom}[2]{\genfrac{[}{]}{0pt}{}{#1}{#2}}

\newcommand{\bcdot}{\boldsymbol{\cdot}}
\def\SL{{\rm SL}}

\begin{document}

\title{{Tiling factorizations of the symmetric group by a conjugacy class and a subgroup}}

\author{\renewcommand{\thefootnote}{\arabic{footnote}}Teng Fang\footnotemark[1]\quad Yong Yang\footnotemark[2]}

\footnotetext[1]{Department of Mathematics, Suqian University, Jiangsu 223800, PR China}

\footnotetext[2]{Department of Mathematics, Texas State University, 601 University Drive, San Marcos, TX 78666, USA}

\renewcommand{\thefootnote}{}
\footnotetext{{\em E--mail addresses}: \texttt{tfangfm@foxmail.com} (T. Fang), \texttt{yang@txstate.edu} (Y. Yang)}

\date{}

\maketitle

\begin{abstract}
We classify the pairs $(X,H)$ for which every element of $S_n$ has the
same positive number of representations as $xh$ with $x\in X$ and
$h\in H$, where $X$ is a conjugacy class and $H$ is a Young subgroup
or a maximal subgroup. For $H=S_a\wr S_b$ in its imprimitive action
with $a,b\ge3$, the only such class consists of the $ab$-cycles.
For primitive maximal subgroups there are exactly five pairs up to
permutation equivalence, in degrees $5$, $6$, $8$ and $10$.



\end{abstract}

\section{Introduction}

All groups in this paper are finite. Let $X$ and $Y$ be nonempty
subsets of a group $G$. We write
$rG=X\bcdot Y$ if each element of $G$ has exactly $r$ representations
as $xy$ with $x\in X$ and $y\in Y$, where $r$ is a positive integer.
We call $(X,Y)$ an \emph{$r$-fold tiling} of $G$, or a \emph{multiple
tiling} when $r$ is unspecified. Counting pairs gives
$r=|X||Y|/|G|$. For example, if $G=HK$ for subgroups $H$ and $K$,
then $(H,K)$ is an $|H\cap K|$-fold tiling.

Tilings of abelian groups have been studied extensively since
Haj\'{o}s proved Minkowski's conjecture~\cite{Hajos42}; see
\cite{SS2009} for an account of this work. For nonabelian groups,
many results concern subsets closed under conjugation, which we call
\emph{normal subsets}. Levy and Mar\'{o}ti studied $1$-tilings by two
normal subsets and proved that every such tiling of a simple group
has a singleton factor~\cite[Corollary~1.3]{levymaroti}.
Related multiple tilings in $\SL_2(q)$ and $\PGL_2(q)$ are studied
in~\cite{FLZ2021,GL,Terada04}. Tilings with $r=1$ also arise in the
study of perfect and total perfect codes in Cayley
graphs~\cite{HXZ18,Zhou2016}.

For the symmetric group $S_n$, Rothaus and Thompson~\cite{Rothaus-Thompson}
considered $1$-tilings $(T,Y)$, where $T$ consists of the identity
and all transpositions. The existence of such tilings remains open
in general. Fang and Xia~\cite{FX2026} also studied the variant in
which the identity is removed from $T$. Somlai, Xia and
Zhou~\cite[Theorem~1.2]{SXZ} proved that a nonidentity conjugacy class
that occurs as a factor in a $1$-tiling of $S_n$ must consist of transpositions. For $A_n$ with $n\ge5$, they proved that no normal subset avoiding the identity can be a factor in a $1$-tiling~\cite[Theorem~1.3]{SXZ}.

Green and Liebeck~\cite{GL} studied multiple tilings of $S_n$ by a conjugacy class and the Young subgroup $S_k\times S_{n-k}$, where $n>2k$. They constructed families of such multiple tilings and conjectured that a multiple tiling exists precisely when the cycle type of this conjugacy class contains exactly one cycle of each length
$2^i$ for $0\le i\le\lfloor\log_2 k\rfloor$, with all remaining
cycles having length greater than $k$~\cite[Conjecture~2.3]{GL}.
Fang and Li~\cite[Theorem~1.1]{FL} proved this conjecture.
These results lead to the following problems.
\begin{problem}
\label{prob:Sn=XH}
Determine all multiple tilings $(X,H)$ of $S_n$, where $X$ is a conjugacy class and $H$ is a subgroup.
\end{problem}

\begin{problem}
\label{prob:Simple=XH}
Determine all multiple tilings $(X,H)$ of a nonabelian simple group $G$, where $X$ is a conjugacy class and $H$ is a subgroup.
\end{problem}

We consider Problem~\ref{prob:Sn=XH} and solve it for Young subgroups
and maximal subgroups, leaving Problem~\ref{prob:Simple=XH} for future work. We write $x^G$ for the conjugacy class of $x\in G$, and
$\mu\vdash n$ to indicate that $\mu$ is a partition of $n$.
For a partition $\mu=(\mu_1,\ldots,\mu_l)$ of $n$, a
\emph{Young subgroup} $Y_\mu$ is the subgroup preserving each part of a
fixed decomposition of the underlying set into parts of sizes
$\mu_1,\ldots,\mu_l$. Thus $Y_\mu\cong\prod_i S_{\mu_i}$.
We show that, among proper Young subgroups, only the case
settled in \cite[Theorem~1.1]{FL} can occur.

\begin{theorem}\label{thm:young-final}
Let $\mu\vdash n$, let $Y_\mu$ be a Young subgroup of shape $\mu$, and let $X=x^{S_n}$ be a conjugacy class. Then $rS_n=X\bcdot Y_\mu$ for some positive integer $r$ if and only if one of the following holds.
\begin{enumerate}[label=\textup{(\roman*)}]

\item $\mu=(n)$, in which case $Y_\mu=S_n$ and $X$ is arbitrary.

\item $\mu=(n-k,k)$ with $1\le k<n/2$, and the cycle type of $x$ contains exactly one cycle of each length $2^i$ for $0\leq i\leq\lfloor\log_2 k\rfloor$, with all remaining cycles having length at least $k+1$.

\end{enumerate}
In each case we have $r={|X||Y_\mu|}/{n!}$.

\end{theorem}

We turn to maximal subgroups. Write $N_k(x)$ for the number of $k$-subsets
fixed setwise by $x$. We use $S_a\wr S_b$ for the stabilizer of
a partition of $ab$ points into $b$ blocks of size $a$.
In the primitive cases below, $\AGL_1(5)$ acts on the affine line,
and the projective groups act on their projective lines.

\begin{theorem}\label{thm:maximal-final}
Let $M$ be a maximal subgroup of $S_n$ and $X=x^{S_n}$.
Then $(X,M)$ is a multiple tiling of $S_n$ of multiplicity
$r=|M|/|C_{S_n}(x)|$ if and only if
one of the following holds, up to permutation equivalence.
\begin{enumerate}[label=\textup{(\alph*)}]
\item $M$ is intransitive and $(X,M)$ is as in
Theorem~\ref{thm:young-final}\textup{(ii)}.
\item $M=S_a\wr S_b$ is imprimitive, where $a,b\ge2$ and $n=ab$.
The possibilities are
\[
\begin{array}{ll}
 b=2 & N_{2i}(x)=N_{2i-1}(x)\quad(1\le i\le\lfloor a/2\rfloor),\\
 a=2,\ b=4 & x\text{ has type }(8)\text{ or }(4,2,1,1),\\
 b\ge3,\ (a,b)\ne(2,4) & x\text{ is an }n\text{-cycle}.
\end{array}
\]
\item $M$ is primitive and $(X,M)$ occurs in the following table.
\[
\begin{array}{c|c|c}
M&\text{cycle type of }X&r\\ \hline
\AGL_1(5)<S_5&(5)&4\\
\PGL_2(5)<S_6&(6)&20\\
\PGL_2(5)<S_6&(5,1)&24\\
\PGL_2(7)<S_8&(7,1)&48\\
\PGammaL_2(9)<S_{10}&(10)&144.
\end{array}
\]
\end{enumerate}

\end{theorem}

The proof rests on two consequences of the character criterion in
Lemma~\ref{lem:criterion}. First, $X$ meets $M$, and for $x\in X\cap M$ we have
$C_{S_n}(x)\le M$ by Corollary~\ref{cor:unique}. In particular,
each cycle of $x$, regarded as a permutation fixing the other
points, belongs to $M$. Second, each nonprincipal constituent of
the coset character must vanish at $x$. For imprimitive groups we use two-row and three-row
partitions to restrict the shortest cycle of $x$. For primitive groups
the first observation allows us to apply \cite[Theorem~1.2]{Jones},
leaving only full cycles and cycles with one fixed point.

\section{Preliminaries}

We write $\Irr(G)$ for the set of irreducible complex characters of
$G$, and $[\,\cdot,\cdot\,]$ for the usual character inner product.
For $H\le G$, let $1_H^G$ denote the permutation character on the set $G/H$ of left cosets,
and let $W^H$ be the fixed space of $H$ on a complex $G$-module $W$.
We use $\bigwedge^j W$ and $\operatorname{Sym}^j W$ for exterior and
symmetric powers. For $A\subseteq G$, write
$\widehat A=\sum_{a\in A}a\in\mathbb CG$.

\begin{lemma}\label{lem:criterion}
Let $X=x^G$ be a conjugacy class of $G$ and $H\leq G$. Then $rG=X\bcdot H$ for some positive integer $r$ if and only if $\chi(x)=0$ for every nonprincipal $\chi\in\Irr(G)$ occurring in $1_H^G$. Moreover, in this case $r={|X||H|}/{|G|}$.
\end{lemma}

\begin{proof}
On an irreducible module $W$ with character $\chi$, the class sum
$\widehat X$ acts as the scalar $|X|\chi(x)/\chi(1)$ by Schur's
lemma and comparison of traces. Also, $\widehat H/|H|$ projects
onto $W^H$, which is nonzero precisely when $\chi$ occurs in
$1_H^G$ by Frobenius reciprocity. Consequently, the vanishing condition holds if and only if
$\widehat X\widehat H$ acts as zero on every nontrivial irreducible
module. On the trivial module it acts as $|X||H|$. Since the group algebra
is semisimple, this is equivalent to
\[
\widehat X\widehat H=\frac{|X||H|}{|G|}\widehat G.
\]
The coefficient of each element counts its representations.
This proves both directions and the formula for $r$.
\end{proof}

Conjugating $H$ preserves the tiling condition because $X$ is a class.

\begin{corollary}\label{cor:unique}
Let $X=x^G$ be a conjugacy class of $G$ and $H\leq G$. If $(X,H)$ is a multiple tiling of $G$, then the following statements hold.
\begin{enumerate}
  \item[{\rm (i)}] $1_H^{G}(x)=1$, that is, $x$ has a unique fixed point in the permutation action on $G/H$.
  \item[{\rm (ii)}] $x$ lies in exactly one conjugate of $H$ and $N_{G}(H)=H$. If $x\in H$, then $x^G\cap H=x^H$ and $N_G(\langle x\rangle)\le H$.
In particular, $C_G(x)=C_H(x)$.
\end{enumerate}

\end{corollary}

\begin{proof}
The principal character has multiplicity one in $1_H^G$, so
Lemma~\ref{lem:criterion} gives $1_H^G(x)=1$. A coset $gH$ is fixed
precisely when $x\in gHg^{-1}$. Each conjugate of $H$ arises from
$[N_G(H):H]$ cosets, proving the first two assertions of (ii).
If $x\in H$, the unique fixed coset is $H$. Hence $g^{-1}xg\in H$
implies $g\in H$. This proves $x^G\cap H=x^H$ and, since every
element normalizing $\langle x\rangle$ conjugates $x$ into $H$,
also $N_G(\langle x\rangle)\le H$.
\end{proof}

For a partition $\lambda\vdash n$, write $S^\lambda$ for the complex
Specht module and $\chi^\lambda$ for its character. Exponents in
partitions indicate multiplicities. We shall use the following
description of tilings by the class of full cycles.

\begin{lemma}\label{lem:signed-subsets}
Let $n\ge2$, $H\le S_n$, and let $X$ be the class of $n$-cycles. Then $(X,H)$ is a multiple tiling of $S_n$ if and only if, for every subset $A\subseteq\{1,\ldots,n\}$ with $|A|\ge2$, some element of $H_A$ induces an odd permutation of $A$, where $H_A$ is the setwise stabilizer of $A$ in $H$.
\end{lemma}

\begin{proof}
Let $W=\mathbb C^n$ be the permutation module and
$V=S^{(n-1,1)}$ its standard summand. For the usual basis $e_1,\ldots,e_n$ of $W$, the vectors
$e_{i_1}\wedge\cdots\wedge e_{i_k}$ with $i_1<\cdots<i_k$ form
a basis of $\bigwedge^k W$. The span of the vectors corresponding
to the $H$-orbit of a $k$-subset $A$ affords the character induced
from the sign of the action of $H_A$ on $A$. By Frobenius reciprocity, this orbit
contributes a one-dimensional fixed space precisely when every element of $H_A$
acts evenly on $A$. Thus the stated condition is equivalent to
$(\bigwedge^kW)^H=0$ for $2\le k\le n$. Since $W=1\oplus V$, we have
\[
\bigwedge^kW\cong\bigwedge^kV\oplus\bigwedge^{k-1}V.
\]
Hence these fixed spaces vanish if and only if
$(\bigwedge^jV)^H=0$ for $1\le j\le n-1$.
The modules $\bigwedge^jV$ afford the hook characters
$\chi^{(n-j,1^j)}$. By the Murnaghan--Nakayama rule,
these are exactly the nonprincipal irreducible characters that are
nonzero on an $n$-cycle. Lemma~\ref{lem:criterion} completes the proof.
\end{proof}

The following observation will be useful for imprimitive groups.
If $x\in S_{ab}$ and $C_{S_{ab}}(x)\le S_a\wr S_b$, then every
cycle in the disjoint-cycle decomposition of $x$ belongs to
$S_a\wr S_b$.

\begin{lemma}\label{lem:wreath-cycle}
Let $a,b\ge2$. If $u\in S_a\wr S_b$ is an $\ell$-cycle with $\ell>1$, then either $\ell\le a$, or $\ell=ad$ for some $2\le d\le b$.
\end{lemma}

\begin{proof}
Let $\mathcal B$ be the system of $b$ blocks. If $u$ fixes every block setwise, its unique nontrivial cycle is contained in one block, and $\ell\le a$. Otherwise $u$ cyclically permutes some $d\ge2$ blocks. Their union is $u$-invariant and every point in it is moved. Since $u$ has a single nontrivial cycle, these $ad$ points form its support. Hence $\ell=ad$.
\end{proof}

\section{Young subgroups}

By Young's rule and the positivity criterion for Kostka numbers
\cite[Sections~2.4 and 2.11]{Sagan2001}, \cite[Corollary~2.2.22]{JK},
$\chi^\lambda$ occurs in $1_{Y_\mu}^{S_n}$ if and only if $\lambda$
dominates $\mu$, that is,
$\sum_{j=1}^i\lambda_j\ge\sum_{j=1}^i\mu_j$ for every $i$, with
missing parts taken to be zero.

\begin{proposition}\label{prop:threeparts}
If $\mu\vdash n$ has at least three parts, then there exists no multiple tiling $(X,Y_\mu)$ of $S_n$ such that $X$ is a conjugacy class.
\end{proposition}

\begin{proof}
If $n=3$, the subgroup is trivial and no conjugacy class is all of $S_3$.
Suppose $n\ge4$. The partitions $(n-1,1)$, $(n-2,2)$ and $(n-2,1,1)$
all dominate $\mu$. If $x$ belongs to a tiling class, the vanishing of
$\chi^{(n-1,1)}(x)$ implies that $x$ has exactly one fixed point.
Writing $a_2$ for the number of transpositions in the cycle type of $x$,
we then have
\[
 \chi^{(n-2,2)}(x)=a_2-1,\qquad
 \chi^{(n-2,1,1)}(x)=-a_2.
\]
Indeed, the first formula follows from the action on pairs, and the
second from the exterior square of the standard module
\cite[Exercise~4.15]{Fulton91}. These values cannot both vanish.
\end{proof}

\begin{proof}[Proof of Theorem~\ref{thm:young-final}]
The case $Y_\mu=S_n$ is immediate. Proposition~\ref{prop:threeparts}
leaves only two-part partitions for proper Young subgroups. If the
parts are equal, a permutation interchanging the two parts normalizes
$Y_\mu$ but lies outside it, contrary to Corollary~\ref{cor:unique}.
The remaining case follows from \cite[Theorem~1.1]{FL}.
\end{proof}

\section{Imprimitive maximal subgroups}\label{sec:impri-maxi}

Throughout this section, $a,b\ge2$, the block size is $a$, and the
number of blocks is $b$. Thus $n=ab$ and $M=S_a\wr S_b$ in its
natural imprimitive action.

\subsection{Full cycles}

\begin{theorem}\label{thm:full-imprimitive}
Let $X$ be the class of $ab$-cycles. Then
\[
        rS_{ab}=X\bcdot(S_a\wr S_b),
        \qquad
        r=\frac{(a!)^b b!}{ab}.
\]
\end{theorem}

\begin{proof}
Let $A$ be a subset of at least two points. If $A$ meets some block
in at least two points, a transposition within that block stabilizes
$A$ and acts oddly on it. Otherwise, $A$ meets every block in at most
one point. Interchanging two occupied blocks by a bijection taking
their selected points to each other again induces a transposition
on $A$. Lemma~\ref{lem:signed-subsets} gives the tiling, and
Lemma~\ref{lem:criterion} gives $r=|M|/n=(a!)^bb!/(ab)$.
\end{proof}

\subsection{Permutation characters and plethysm}

We write $h_j$ and $s_\lambda$ for the complete homogeneous and Schur
symmetric functions, respectively. Their Hall inner product, also written $[f,g]$, corresponds to
the character inner product under the Frobenius characteristic map. Under this map,
$1_{S_a\wr S_b}^{S_{ab}}$ corresponds to the plethysm $h_b[h_a]$.
For a power series $F(t)$, write $[t^k]F(t)$ for the coefficient
of $t^k$. We use analogous notation for several variables.

Let $s_k$ denote the number of $M$-orbits on $k$-subsets of the underlying set.
An orbit is determined by the multiset of intersection sizes with the
$b$ blocks. The generating polynomial is the Gaussian binomial coefficient
\[
        \sum_{k=0}^{ab}s_kq^k=\qbinom{a+b}{a}_q
        =\prod_{i=1}^a\frac{1-q^{b+i}}{1-q^i}.
\]

Let $\pi_k$ be the permutation character of $S_{ab}$ on $k$-subsets.
For $1\le k\le\lfloor n/2\rfloor$,
\[
        \chi^{(ab-k,k)}=\pi_k-\pi_{k-1}.
\]
Hence
\[
[1_M^{S_{ab}},\chi^{(ab-k,k)}]=s_k-s_{k-1}.
\]

For $x\in S_n$, let $N_k(x)$ be the number of $x$-invariant $k$-subsets
and let $a_j$ be the number of $j$-cycles of $x$. Define the
invariant-subset polynomial by
\begin{equation}\label{eq:subset-generating}
        A_x(t)=\sum_{k=0}^{ab}N_k(x)t^k
        =\prod_{j\geq1}(1+t^j)^{a_j}.
\end{equation}
If $rS_n=x^{S_n}\bcdot M$, Lemma~\ref{lem:criterion} therefore gives
\[
s_k>s_{k-1}
\quad\Longrightarrow\quad
N_k(x)=N_{k-1}(x).
\]

For positive integers $a,b$ and $\lambda\vdash ab$, define
\[
 c_{a,b}(\lambda)
 =[1_{S_a\wr S_b}^{S_{ab}},\chi^\lambda]
 =[h_b[h_a],s_\lambda].
\]
We add partitions componentwise, regarding missing parts as zero.
For a partition $\nu$, write $2\nu=(2\nu_1,2\nu_2,\ldots)$.

\begin{lemma}\label{lem:plethysm-products}
Let $a,b,d$ be positive integers. The following implications hold:
\[
\begin{aligned}
c_{a,b}(\lambda)>0,\quad c_{a,d}(\mu)>0
&\quad\Longrightarrow\quad
c_{a,b+d}(\lambda+\mu)>0,\\
c_{a,b}(\lambda)>0,\quad c_{d,b}(\mu)>0
&\quad\Longrightarrow\quad
c_{a+d,b}(\lambda+\mu)>0.
\end{aligned}
\]
In particular, if $c_{a,b}(\lambda)>0$, then
$c_{a,b+1}(\lambda+(a))>0$ and $c_{a+1,b}(\lambda+(b))>0$.
\end{lemma}

\begin{proof}
For a complex vector space $V$ of sufficiently large dimension,
$c_{a,b}(\lambda)$ is the multiplicity of the irreducible
$\operatorname{GL}(V)$-module of highest weight $\lambda$ in
$\operatorname{Sym}^b(\operatorname{Sym}^a V)$.
Multiplication of highest weight vectors in the symmetric algebra
$\operatorname{Sym}(\operatorname{Sym}^a V)$ proves the first assertion:
the product of two nonzero vectors is nonzero and has weight
$\lambda+\mu$.

For the second assertion, regard
$\operatorname{Sym}^b(\operatorname{Sym}^a V)$ as the subspace
\[
 \bigl((\operatorname{Sym}^a V)^{\otimes b}\bigr)^{S_b}
\]
of $\operatorname{Sym}(V^{\oplus b})$, where $S_b$ permutes the
summands. Products of invariant highest weight vectors of multidegrees
$(a,\ldots,a)$ and $(d,\ldots,d)$ are invariant highest weight vectors
of multidegree $(a+d,\ldots,a+d)$. Again the product is nonzero.
The last two inequalities follow from $c_{a,1}((a))=c_{1,b}((b))=1$.
\end{proof}

The two-row character indexed by $(n-k,k)$ is useful when $k$
is the shortest cycle length and $2\le k\le n/2$, since its value is then $N_k(x)>0$.
When this constituent is unavailable, a three-row character can have
the same value. To obtain both kinds of constituents, we use the
following four coefficients together with
Lemma~\ref{lem:plethysm-products}.
\[
\begin{array}{c|c|c|c}
a&b&\lambda&c_{a,b}(\lambda)\\ \hline
3&3&(5,2,2)&1\\
4&3&(6,4,2)&1\\
3&4&(6,6)&1\\
3&6&(8,8,2)&1.
\end{array}
\]
For a weak composition $\alpha=(\alpha_1,\ldots,\alpha_t)$ of $n$, write
$M^\alpha=1_{S_{\alpha_1}\times\cdots\times S_{\alpha_t}}^{S_n}$
for the Young permutation character, omitting zero parts.
For a partition $(u,v,2)$, the Jacobi--Trudi identity gives
\[
\begin{aligned}
\chi^{(u,v,2)}={}&M^{(u,v,2)}-M^{(u,v+1,1)}-M^{(u+1,v-1,2)}\\
&+M^{(u+1,v+1)}+M^{(u+2,v-1,1)}-M^{(u+2,v)}.
\end{aligned}
\]
For $x\in S_n$, let $D_x(r,s)$ be the number of ordered pairs
of disjoint $x$-invariant subsets of sizes $r,s$, and let $a_j$ be
its number of $j$-cycles. In particular,
$D_x(r,0)=N_r(x)$. Because an invariant subset is a union of cycles,
\[
 D_x(r,s)=[y^rz^s]\prod_{j\ge1}(1+y^j+z^j)^{a_j}.
\]
Thus the preceding identity gives
\begin{equation}\label{eq:three-row-value}
\begin{aligned}
\chi^{(u,v,2)}(x)={}&D_x(v,2)-D_x(v+1,1)-D_x(v-1,2)\\
 &+N_{v+1}(x)+D_x(v-1,1)-N_v(x).
\end{aligned}
\end{equation}
For calculating multiplicities, we use the corresponding orbit counts.
Let $O_{a,b}(r,s)$ be the number of $S_a\wr S_b$-orbits on ordered
pairs of disjoint subsets of sizes $r,s$. An orbit is determined by
the multiset of intersection sizes with the blocks, so
\[
 O_{a,b}(r,s)
 =[t^by^rz^s]\prod_{\substack{i,j\ge0\\i+j\le a}}
            (1-ty^iz^j)^{-1}.
\]
The six permutation characters in the Jacobi--Trudi identity have the
following inner products with $1_{S_a\wr S_b}^{S_{ab}}$, in the same order:
\[
\begin{array}{c|c|rrrrrr}
(a,b)&\lambda&1&2&3&4&5&6\\ \hline
(3,3)&(5,2,2)&7&5&4&3&2&2\\
(4,3)&(6,4,2)&15&9&11&4&6&4\\
(3,6)&(8,8,2)&38&18&36&8&17&8.
\end{array}
\]
Taking the signs $+,-,-,+,+,-$ in each row gives $1$, as claimed.  For the remaining coefficient, the numbers of $S_3\wr S_4$-orbits on $5$- and $6$-subsets are $4$ and $5$, so
\[
c_{3,4}(6,6)=5-4=1.
\]

\begin{lemma}\label{lem:needed-constituents}
Let $a,b\ge3$ and $n=ab$.
\begin{enumerate}[label=\textup{(\roman*)}]
\item We have $c_{a,b}(n-4,2,2)>0$. If $a\ge4$, then also
$c_{a,b}(n-6,4,2)>0$.
\item Let $k=aj$ with $2\le j\le b/2$.
If $a$ or $j$ is even, then
$c_{a,b}(n-k,k)>0$.
If $a$ and $j$ are both odd, then
$c_{a,b}(n-k-1,k-1,2)>0$.
\end{enumerate}
\end{lemma}

\begin{proof}
Part~(i) follows from $c_{3,3}(5,2,2)=c_{4,3}(6,4,2)=1$
and Lemma~\ref{lem:plethysm-products}, which adds all new boxes to
the first row.

For part~(ii), it suffices by Lemma~\ref{lem:plethysm-products}
to treat $b=2j$, since increasing $b$ adds $a(b-2j)$ to the first part.
For block size $2$, the standard decomposition~\cite[Chapter~I, Section~8]{Mac}
\[
 h_{2j}[h_2]=\sum_{\nu\vdash 2j}s_{2\nu}
\]
contains $s_{(2j,2j)}$, so
\[
 c_{2,2j}(2j,2j)=1.
\]
If $a$ is even, combining $a/2$ copies of this constituent gives
$c_{a,2j}(aj,aj)>0$.

Suppose next that $a$ is odd.  We begin with block size $3$.  When $j$ is even, applying the first inequality of
Lemma~\ref{lem:plethysm-products} to $(6,6)$ repeatedly gives
\[
 c_{3,2j}(3j,3j)>0.
\]
When $j$ is odd, necessarily $j\ge3$, and the constituent
$c_{3,6}(8,8,2)=1$, together with $(j-3)/2$ copies of
$c_{3,4}(6,6)=1$, gives
\[
 c_{3,2j}(3j-1,3j-1,2)>0.
\]
For odd $a\ge5$, apply the second inequality of
Lemma~\ref{lem:plethysm-products} another $(a-3)/2$ times, using
$(2j,2j)$ at each step. This gives the required partition in both
parities of $j$, and the result follows for all $b\ge2j$.
\end{proof}

\subsection{The case $a,b\ge3$}

\begin{theorem}\label{thm:imprimitive-at-least-three}
Let $a,b\ge3$, let $M=S_a\wr S_b<S_{ab}$, and let $X=x^{S_{ab}}$.
Then $rS_{ab}=X\bcdot M$ for some positive integer $r$ if and only if
$x$ is an $ab$-cycle.
\end{theorem}

\begin{proof}
Full cycles give a tiling by Theorem~\ref{thm:full-imprimitive}.
Conversely, suppose that a tiling exists. We may choose $x\in X\cap M$, so
$C_{S_n}(x)\le M$ by Corollary~\ref{cor:unique}\textup{(ii)}.
Let $d=\min(a,b)$ and $L=\max(a,b)$. For $2\le k\le L<n/2$,
\[
\begin{aligned}
s_k-s_{k-1}
&=[q^k](1-q)\qbinom{d+L}{d}_q\\
&=[q^k]\frac{\prod_{i=1}^{d}(1-q^{L+i})}
{\prod_{i=2}^{d}(1-q^i)}
=[q^k]\prod_{i=2}^{d}(1-q^i)^{-1}>0.
\end{aligned}
\]
The last coefficient is positive because $d\ge3$ and every integer
$k\ge2$ is a nonnegative integer combination of $2$ and $3$.
The character criterion gives
\[
N_1(x)=N_2(x)=\cdots=N_L(x)=c.
\]
In particular,
\[
a_1=c,\qquad a_2=c-\binom c2,\qquad
a_3=c-\binom c3-ca_2.
\]
Since $a_2\ge0$, we have $c\in\{0,1,2,3\}$.
By Lemma~\ref{lem:needed-constituents}\textup{(i)}, $\chi^{(n-4,2,2)}$ occurs
in $1_M^{S_n}$. In \eqref{eq:three-row-value}, the two terms $N_3(x)$ and $N_2(x)$
cancel. The first term is
$6\binom c4+2\binom c2a_2+a_2(a_2-1)$, according as the two sets
contain zero, one or two $2$-cycles in total. The remaining values are
$D_x(3,1)=4\binom c4+c(c-1)a_2+ca_3$,
$D_x(1,2)=3\binom c3+ca_2$, and $D_x(1,1)=c(c-1)$. Therefore
\[
\begin{aligned}
\chi^{(n-4,2,2)}(x)
&=2\binom c4-3\binom c3+c(c-1)+a_2(a_2-c-1)-ca_3\\
&=-c(c-2)^2.
\end{aligned}
\]
Thus $c=0$ or $2$.

Suppose that $c=2$. The transposition of the two fixed points belongs
to $C_{S_n}(x)\le M$, so the fixed points lie in the same block.
If $a=3$, this block is fixed by $x$ and its third point must also be
fixed, a contradiction. Hence $a\ge4$.
The equalities $N_1=N_2=N_3=N_4=2$ now give
\[
a_1=2,\qquad a_2=a_4=1,\qquad a_3=0.
\]
Also $a_5=0$: for $L\ge5$, this follows from $N_5=2+a_5=2$;
for $L=4$, a component $5$-cycle is excluded by
Lemma~\ref{lem:wreath-cycle}, since $a=4$.
Formula~\eqref{eq:three-row-value} with $v=4$ gives the six values
$2,2,0,2,2,2$, respectively. Hence
\begin{equation}\label{eq:short-cycle-values}
\chi^{(n-6,4,2)}(x)=2.
\end{equation}
This contradicts Lemma~\ref{lem:needed-constituents}\textup{(i)} and the
character criterion. Therefore $c=0$.

Every cycle of $x$ consequently has length greater than $L$.
If $x$ has more than one cycle, let $k$ be its least cycle length.
Then $a<k\le n/2$ and Lemma~\ref{lem:wreath-cycle} gives $k=aj$
for some $2\le j\le b/2$. If $a$ or $j$ is even,
Lemma~\ref{lem:needed-constituents}\textup{(ii)} gives $\chi^{(n-k,k)}$,
with
\[
\chi^{(n-k,k)}(x)=N_k(x)-N_{k-1}(x)=N_k(x)>0.
\]
If $a$ and $j$ are both odd, the same lemma gives
$\chi^{(n-k-1,k-1,2)}$. In the Jacobi--Trudi identity for its character, the term
$M^{(n-k,k)}$ has value $N_k(x)$ and positive sign. Every other term
has value zero because it requires an invariant subset of size
between $1$ and $k-1$. Hence
\[
\chi^{(n-k-1,k-1,2)}(x)=N_k(x)>0.
\]
Both cases contradict the character criterion. Thus $x$ is a full cycle.
\end{proof}

\subsection{Two blocks}

For $M=S_a\wr S_2<S_{2a}$ one has the multiplicity-free identity
\begin{equation}\label{eq:two-block-character}
        1_M^{S_{2a}}
        =\sum_{i=0}^{\lfloor a/2\rfloor}
          \chi^{(2a-2i,2i)}.
\end{equation}
Indeed, the permutation module on partitions into two unordered
$a$-sets embeds in the permutation module on $a$-subsets by sending the basis vector for $\{A,A^c\}$ to the sum of the two
basis vectors for $A$ and $A^c$. By Young's rule the latter has exactly the
constituents $\chi^{(2a-k,k)}$, $0\le k\le a$, each with multiplicity
one. For $0\le k\le a$, the number of $M$-orbits on $k$-subsets is
$\lfloor k/2\rfloor+1$, since such an orbit is determined by the
unordered pair of intersection sizes with the two blocks. Hence for $k\ge1$
the multiplicity of $\chi^{(2a-k,k)}$ is
$\lfloor k/2\rfloor-\lfloor(k-1)/2\rfloor$. This proves
\eqref{eq:two-block-character}.

\begin{theorem}\label{thm:two-block}
Let $M=S_a\wr S_2<S_{2a}$ and let $x\in S_{2a}$. Then
\[
        rS_{2a}=x^{S_{2a}}\bcdot M
\]
for some positive integer $r$ if and only if
\begin{equation}\label{eq:two-block-condition}
        N_{2i}(x)=N_{2i-1}(x)
        \qquad
        1\leq i\leq\lfloor a/2\rfloor.
\end{equation}
Apart from the full cycle, the admissible cycle types are determined
uniquely by their odd parts. More precisely, let $a_j$ for odd $j\le a$ be nonnegative
integers such that $\sum_{j\le a,\ j\text{ odd}}ja_j$ is positive,
even, and at most $2a$.
The even multiplicities are determined successively by
\[
 B_i(t)=\prod_{j<2i,\ j\ge1}(1+t^j)^{a_j},\qquad
 a_{2i}=[t^{2i-1}]B_i(t)-[t^{2i}]B_i(t),
\]
for $i=1,\ldots,\lfloor a/2\rfloor$. These multiplicities give an admissible cycle type other than $(2a)$
exactly when all these multiplicities are nonnegative
and $\sum_{j=1}^a ja_j=2a$.
\end{theorem}

\begin{proof}
By \eqref{eq:two-block-character}, the nonprincipal constituents are
precisely $\chi^{(2a-2i,2i)}$ for $1\le i\le\lfloor a/2\rfloor$.
Their values at $x$ are $N_{2i}(x)-N_{2i-1}(x)$, proving
\eqref{eq:two-block-condition} by Lemma~\ref{lem:criterion}.

Suppose that a tiling exists and $x$ is not a full cycle.
Choose $x\in M$ within its conjugacy class. Then
$C_{S_{2a}}(x)\le M$ by Corollary~\ref{cor:unique}.
Lemma~\ref{lem:wreath-cycle} shows that every cycle has length at
most $a$. If all lengths were even, the least length $k$ would give
$N_k(x)>0=N_{k-1}(x)$, a contradiction. Thus there is an odd part.
By \eqref{eq:subset-generating},
\[
 N_{2i-1}(x)=[t^{2i-1}]B_i(t),\qquad
 N_{2i}(x)=[t^{2i}]B_i(t)+a_{2i}.
\]
Consequently the equations determine all even multiplicities in turn.
Conversely, every partition obtained by this construction satisfies
\eqref{eq:two-block-condition}.
\end{proof}

If $a$ is odd, the type $(a,a)$ always occurs, since
$N_k(x)=0$ for $1\le k<a$.

For $a=2,3,4$, the admissible cycle types are
\[
\begin{array}{c|l}
a&\text{cycle types}\\ \hline
2&(4),(2,1,1)\\
3&(6),(3,3),(3,2,1),(3,1^3)\\
4&(8),(4,2,1,1).
\end{array}
\]

\subsection{Blocks of size two}

A perfect matching is a partition of the underlying set into pairs.
The stabilizer of a perfect matching on $2b$ points is $S_2\wr S_b$.
The identity $h_b[h_2]=\sum_{\lambda\vdash b}s_{2\lambda}$
used in Lemma~\ref{lem:needed-constituents} gives the
perfect-matching character
\begin{equation}\label{eq:matching-character}
1_{S_2\wr S_b}^{S_{2b}}
=
\sum_{\lambda\vdash b}\chi^{2\lambda}.
\end{equation}
\begin{lemma}\label{lem:unique-matching}
If $rS_{2b}=x^{S_{2b}}\bcdot(S_2\wr S_b)$, then the nontrivial cycle
lengths of $x$ are pairwise distinct and even, and $x$ has either no fixed
points or exactly two fixed points.
\end{lemma}

\begin{proof}
By Corollary~\ref{cor:unique}, $x$ preserves exactly one perfect matching.
Let $C$ be a nontrivial cycle of length $d$.  If a preserved perfect
matching contains an edge joining two points of $C$, invariance forces $d$ to be even and the pairs on $C$ to have
the form $\{c,x^{d/2}(c)\}$ for $c\in C$.
If a point of $C$ is matched to a point of another cycle $D$, then
invariance forces $|C|=|D|$, and there are $d$ invariant matchings between two $d$-cycles. Thus uniqueness forces every nontrivial cycle to be
matched internally and hence to have even length. If two such cycles
had the same length, their internal pairings could be replaced by a
matching between the cycles, contradicting uniqueness. Fixed points must be paired among themselves, and
four or more fixed points admit more than one pairing. Hence there are
either zero or two fixed points.
\end{proof}

\begin{theorem}\label{thm:matching}
Let $M=S_2\wr S_b<S_{2b}$ and let $X=x^{S_{2b}}$. Then
$rS_{2b}=X\bcdot M$ for some positive integer $r$ if and only if the
cycle type of $x$ occurs in the following table:
\[
\begin{array}{c|l}
b&\text{cycle types}\\ \hline
2&(4),(2,1,1),\\
3&(6),\\
4&(8),(4,2,1,1),\\
b\ge5&(2b).
\end{array}
\]
\end{theorem}

\begin{proof}
Full cycles give tilings by Theorem~\ref{thm:full-imprimitive}.
Suppose that $rS_{2b}=x^{S_{2b}}\bcdot M$. By
Lemma~\ref{lem:unique-matching}, the nontrivial cycles of $x$ have
distinct even lengths, and $x$ has zero or two fixed points.

If $x$ has no fixed points and more than one cycle, its least cycle
length $k$ is even and at most $b$. The constituent
$\chi^{(2b-k,k)}$ occurs in \eqref{eq:matching-character}, but
\[
\chi^{(2b-k,k)}(x)=N_k(x)-N_{k-1}(x)=N_k(x)>0,
\]
since no odd-sized subset is invariant. This is impossible.

Suppose that $x$ has two fixed points. The equality
$N_2=N_1=2$ forces exactly one $2$-cycle. This gives type $(2,1,1)$
when $b=2$ and is impossible when $b=3$, since the remaining two
points would give a second $2$-cycle.
For $b\ge4$, the constituent $\chi^{(2b-4,4)}$ gives
$N_4=N_3=2$. As $N_4=1+a_4$, there is exactly one $4$-cycle.
Thus $b=4$ gives type $(4,2,1,1)$.
If $b\ge5$, then $(2b-6,4,2)$ is an even partition and its
character occurs in \eqref{eq:matching-character}. The cycle counts
$a_1=2$, $a_2=a_4=1$ and $a_3=a_5=0$ give, by the same
Jacobi--Trudi calculation as in \eqref{eq:short-cycle-values},
\[
\chi^{(2b-6,4,2)}(x)=2,
\]
again contradicting the character criterion.

It remains to verify the two exceptional types.
When $b=2$, the only nonprincipal constituent is $\chi^{(2,2)}$,
and $\chi^{(2,2)}(2,1,1)=N_2-N_1=0$.
When $b=4$,
\[
1_{S_2\wr S_4}^{S_8}
=\chi^{(8)}+\chi^{(6,2)}+\chi^{(4,4)}
 +\chi^{(4,2,2)}+\chi^{(2,2,2,2)}.
\]
On type $(4,2,1,1)$, the equalities $N_1=N_2=N_3=N_4=2$
give the vanishing of the two-row constituents. The character
$\chi^{(2,2,2,2)}$ also vanishes, since $\chi^{(2,2,2,2)}$ is the product of $\chi^{(4,4)}$
with the sign character. Finally, all six quantities in \eqref{eq:three-row-value} for
$v=2$ have value $2$, so $\chi^{(4,2,2)}(x)=0$.
Lemma~\ref{lem:criterion} proves both tilings.
\end{proof}

\begin{proof}[Proof of Theorem~\ref{thm:maximal-final}\textup{(b)}]
An imprimitive maximal subgroup stabilizes a partition into $b$ blocks
of size $a$, where $a,b\ge2$. By maximality it is the full stabilizer
$S_a\wr S_b$. For $b=2$ apply Theorem~\ref{thm:two-block}.
For $b\ge3$ use Theorem~\ref{thm:matching} if $a=2$ and
Theorem~\ref{thm:imprimitive-at-least-three} otherwise.
\end{proof}

\section{Primitive maximal subgroups}

\begin{proposition}\label{prop:primitive-long}
Suppose that $M<S_n$ is a primitive maximal subgroup and that
$rS_n=x^{S_n}\bcdot M$. Then $x$ has cycle type $(n)$ or $(n-1,1)$.
\end{proposition}

\begin{proof}
If $M\le A_n$, then the sign character occurs in $1_M^{S_n}$
and contradicts Lemma~\ref{lem:criterion}, since it never vanishes.
As $M$ is a proper maximal subgroup, it follows also that
$M\not\ge A_n$. Moreover, $x\ne1$.
After conjugating $M$, assume that $x\in M$.
Every individual cycle of $x$ belongs to $C_{S_n}(x)\le M$.
By \cite[Corollary~1.3]{Jones}, a primitive group not containing
$A_n$ cannot contain a nontrivial cycle with at least three fixed points.
For $n\ge5$, each nontrivial cycle of $x$ therefore has length at least
$n-2$, so $x$ has one such cycle and at most two fixed points.
If it had two fixed points, their transposition would belong to
$C_{S_n}(x)\le M$. A primitive subgroup containing a transposition
is $S_n$, as follows also from \cite[Theorem~1.1]{Jones}. This leaves the two stated types.
For $n\le4$, every proper primitive maximal subgroup is contained in
$A_n$ and has already been excluded.
\end{proof}

For either cycle type in Proposition~\ref{prop:primitive-long},
we may assume $x\in M$ when a tiling exists.
Every automorphism of $\langle x\rangle$ is induced by conjugation
in $S_n$. Indeed, on the support of a cycle of length $\ell$, label the
points by $\mathbb Z/\ell\mathbb Z$ so that $x$ acts by translation
by $1$. Multiplication by a unit induces the corresponding power
automorphism and extends by the identity on the complement.
By Corollary~\ref{cor:unique}\textup{(ii)}, all these automorphisms must
therefore be induced by $M$.

For full cycles we shall use
the following normalizer property. A \emph{projective Singer subgroup}
of $\PGL_d(q)$ is the image of the multiplication group
$\mathbb F_{q^d}^{\times}$ acting on the $d$-dimensional
$\mathbb F_q$-space $\mathbb F_{q^d}$.

\begin{lemma}\label{lem:singer-normalizer}
Let $q=p^f$, let $d\ge2$, and let $C$ be a projective Singer subgroup of $\PGL_d(q)$. Then
\[
 |C|=\frac{q^d-1}{q-1},
\]
and the automorphisms of $C$ induced by $N_{\PGammaL_d(q)}(C)$ are precisely the powers of $p$. Moreover, $p$ has order $df$ modulo $|C|$.
\end{lemma}

\begin{proof}
Identify the natural $d$-dimensional space over $\mathbb F_q$ with $\mathbb F_{q^d}$. The multiplication group $\mathbb F_{q^d}^{\times}$ maps onto $C$, with kernel $\mathbb F_q^{\times}$, and a generator of $C$ acts regularly on the projective points.

The inverse image of $C$ in $\operatorname{GL}_d(q)$ is the full
multiplication group $\mathbb F_{q^d}^{\times}$. Thus a semilinear
map normalizing $C$ normalizes this group. Such a map is
$\mathbb F_p$-linear, and the multiplication group is a Singer
subgroup of $\operatorname{GL}_{df}(p)$. Write $a=T(1)$ for such a map $T$. For $z\ne0$, conjugating
multiplication by $z$ by $T$ gives multiplication by $T(z)/a$,
as is seen by evaluating at $a$. Consequently $z\mapsto T(z)/a$,
with $0$ mapped to $0$, is both additive and multiplicative, hence
a field automorphism.
This gives the usual Singer normalizer description
\cite[p.~497]{Hestenes}
\[
 z\longmapsto az^{p^i}.
\]
Thus the automorphisms induced on $C$ are exactly the powers of $p$.
Since $p^{df}\equiv1\pmod{|C|}$, the order of $p$ modulo $|C|$ divides $df$. If a proper divisor $e$ of $df$ were the order, then $e\le df/2$ and
\[
 p^e-1\le p^{df/2}-1<p^{f(d-1)}<1+p^f+\cdots+p^{f(d-1)}=|C|,
\]
which is impossible. Hence the order is $df$.
\end{proof}

Let $\varphi$ denote Euler's totient function.

\subsection{Full cycles}

Let $M\le S_n$, and let $V=S^{(n-1,1)}$ be the standard module.
For an $n$-cycle $x$, the
identity $\bigwedge^jV\cong S^{(n-j,1^j)}$, the Murnaghan--Nakayama
rule, and Lemma~\ref{lem:criterion} show that a tiling
$rS_n=x^{S_n}\bcdot M$ exists for some positive integer $r$ if and only if
\begin{equation}\label{eq:hook-criterion}
(\bigwedge^jV)^M=0\qquad(1\le j\le n-1).
\end{equation}

\begin{theorem}\label{thm:primitive-full}
Let $M<S_n$ be a primitive maximal subgroup, and let $X$ be the class
of $n$-cycles. Then $rS_n=X\bcdot M$ for some positive integer $r$
if and only if, up to permutation equivalence,
\[
(n,M)=(5,\AGL_1(5)),\quad(6,\PGL_2(5)),\quad
(10,\PGammaL_2(9)).
\]
The corresponding multiplicities are $4$, $20$, and $144$.
\end{theorem}

\begin{proof}
Suppose that a tiling exists. By Corollary~\ref{cor:unique}, $M$ contains an $n$-cycle. The sign
argument in Proposition~\ref{prop:primitive-long} excludes $M\le A_n$.
The classification in~\cite[Theorem~1.2(1)]{Jones} leaves the prime-degree
affine family, the projective family, and the simple groups
$\PSL_2(11)$, $M_{11}$, and $M_{23}$; the last three lie in $A_n$.

In the affine case, maximality gives $n=p$ and $M=\AGL_1(p)$,
with $p\ge5$. If $p\ge7$, consider $A=\{0,1,3\}\subseteq\mathbb F_p$.
An affine map inducing an odd permutation of $A$ must interchange
two points and fix the third. Such a map is a reflection, whose fixed
point is the midpoint of the interchanged pair. No point of $A$ is
the midpoint of the other two when $p\ge7$. Thus $M_A$ induces only
even permutations of $A$, contrary to Lemma~\ref{lem:signed-subsets}.
Hence $p=5$.

In the projective case,
\[
\PGL_d(q)\le M\le\PGammaL_d(q),\qquad
q=p^f,\quad d\ge2,\qquad n=\frac{q^d-1}{q-1}.
\]
We may choose $x$ to generate a projective Singer subgroup
of $\PGL_d(q)$.
Corollary~\ref{cor:unique} requires every automorphism of
$\langle x\rangle$ to be induced by $M$.  By Lemma~\ref{lem:singer-normalizer}, inversion must therefore be a power of $p$ modulo $n$.  Since $p$ has order $df$ modulo $n$, this requires $df$ to be even and
$n\mid p^{df/2}+1$. For $d\ge3$, however,
\[
n=1+p^f+\cdots+p^{f(d-1)}>p^{df/2}+1.
\]
Hence $d=2$.

The same argument shows that
\[
(\mathbb Z/n\mathbb Z)^\times=\langle p\rangle,
\qquad n=p^f+1,\qquad\varphi(n)=2f.
\]
As $n\ge3$ and its unit group is cyclic, the Chinese remainder
theorem implies that $n$ is $4$, an odd prime power, or twice an
odd prime power. Indeed, two distinct odd prime divisors or an
odd prime divisor together with $4\mid n$ give distinct involutions,
as does $8\mid n$.
If $p$ is odd, $n$ is even and $\varphi(n)\ge n/3$, so
$p^f+1\le6f$. This forces $f\le2$; for $f=1$ we have $p=3,5$,
and for $f=2$ we have $p=3$.
If $p=2$, then $n$ is an odd prime power and
$\varphi(n)\ge2n/3$. Thus $2^f+1\le3f$, which forces $f\le3$.
Consequently
\[
q\in\{2,3,4,5,8,9\}.
\]
For $q=2,3$, the projective group is the whole symmetric group.
For $q=4$, the only proper possibility is $A_5$.
For $q=8$, $\PGammaL_2(8)\le A_9$, since $\PGL_2(8)$ is simple
and the field automorphism group has odd order.
Maximality therefore leaves only $\PGL_2(5)<S_6$ and
$\PGammaL_2(9)<S_{10}$.

For $\AGL_1(5)$, every pair is interchanged by an affine reflection.
The same reflection acts oddly on the complementary triple, since
its cycle type on the five points is $(2,2,1)$. A point stabilizer
contains a $4$-cycle, which acts oddly on both its support and the
whole set. Lemma~\ref{lem:signed-subsets} therefore proves the tiling.

For $\PGL_2(5)$, $3$-transitivity gives odd permutations in the
stabilizers of subsets of sizes two and three. A $4$-subset may be
assumed to be $\mathbb F_5^{\times}$, after mapping its complement
to $\{0,\infty\}$. Multiplication by $2$ is a $4$-cycle on this
subset. A $5$-subset may be assumed to be $\mathbb F_5$, after
mapping its omitted point to $\infty$. The same multiplication map
acts oddly on this subset and on the whole projective line.
Lemma~\ref{lem:signed-subsets} again applies.

For $M=\PGammaL_2(9)$, we calculate the fixed-space dimensions
in \eqref{eq:hook-criterion} together. Let
\[
F_M(t)=\sum_{j=0}^{9}\dim(\bigwedge^jV)^Mt^j.
\]
If $g$ has cycle lengths $c_1,\ldots,c_s$, the exterior-power
characters give
\begin{equation}\label{eq:invariant-hook-polynomial}
F_M(t)=\frac1{|M|}\sum_{g\in M}
\frac{\prod_i(1-(-t)^{c_i})}{1+t}.
\end{equation}
The cycle counts can be obtained directly on the projective line.
Write $\mathbb F_9=\mathbb F_3[u]/(u^2+1)$. For $\sigma=1$ or the Frobenius automorphism $z\mapsto z^3$,
the group consists of the maps
\[
 z\longmapsto\frac{\alpha z^\sigma+\beta}{\gamma z^\sigma+\delta},
 \qquad \alpha\delta-\beta\gamma\ne0.
\]
With $\gamma=0$ normalize $\delta=1$, giving $8\cdot9$ choices.
Otherwise normalize $\gamma=1$, choose $\alpha,\delta$ freely and
exclude $\beta=\alpha\delta$, giving $9^2\cdot8$ choices.
Each map occurs once. In the second case $(-\delta)^{\sigma^{-1}}$
maps to $\infty$ and $\infty$ maps to $\alpha$. In the first case
$\infty$ is fixed. Following the orbits on the ten points gives
\[
\begin{aligned}
&1^{10}:1,\quad10:144,\quad5^2:144,\quad8\,2:180,\quad8\,1^2:180,\\
&6\,3\,1:240,\quad4^2 1^2:270,\quad4^2 2:90,\quad3^3 1:80,\\
&2^5:36,\quad2^4 1^2:45,\quad2^3 1^4:30.
\end{aligned}
\]
Since $|M|=1440$, equation~\eqref{eq:invariant-hook-polynomial}
gives $F_M(t)=1$, as required by \eqref{eq:hook-criterion}.
In each of the three cases, $r=|M|/n$ gives the stated multiplicity.
\end{proof}

\subsection{Cycles with one fixed point}\label{subsec:one-fixed-point}

Suppose that $M<S_n$ is a primitive maximal subgroup and
$rS_n=x^{S_n}\bcdot M$, where $x$ has cycle type $(n-1,1)$.  Jones's
classification~\cite[Theorem~1.2(2)]{Jones} leaves an affine family, a
projective family, and three Mathieu groups.  The Mathieu groups, as well
as the simple projective groups in the classification, lie in the alternating group
and are excluded by the sign character.  Thus it remains to rule out the
affine family and then treat $\PGL_2(p)$ in degree $p+1$.
In the affine case, write $n=p^d\ge5$, the smaller degrees having
already been excluded. Every semilinear affine group of this degree
lies in the full affine group $\AGL_d(p)$, which is a proper subgroup
of $S_n$. Maximality therefore gives $M=\AGL_d(p)$.
We may choose $x$ to be multiplication by a generator of
$\mathbb F_{p^d}^{\times}$, acting on the additive group of
$\mathbb F_{p^d}$. Such an element is called a Singer cycle in
$\operatorname{GL}_d(p)$.
By Corollary~\ref{cor:unique}\textup{(ii)}, some element of $M$ inverts
$x$. Such an element fixes the origin and therefore belongs to
$\operatorname{GL}_d(p)$. Applying the linear Singer normalizer description from~\cite[p.~497]{Hestenes} gives
\[
p^i\equiv-1\pmod{p^d-1}
\qquad\text{for some }0\le i<d.
\]
This is impossible because $p^i\le p^{d-1}<p^d-2$.

Thus only $M=\PGL_2(p)$ remains.  For a cycle of type $(n-1,1)$ the Murnaghan--Nakayama
rule leaves only partitions whose diagram becomes a border strip
after removal of its upper left box. Apart from $(n)$ and $(1^n)$,
these are precisely $(n-j-1,2,1^{j-1})$ for $1\le j\le n-3$.
Indeed, the second row must have length at least two for connectivity,
and a longer second row or a second box in the third row would give
a $2$ by $2$ square. We use the branching rule to compute their values.

\begin{lemma}\label{lem:near-hook-value}
Let $1\le j\le n-3$ and $\lambda_j=(n-j-1,2,1^{j-1})$.
For $g\in S_n$, let
$a_1(g)$ denote its number of fixed points, and write
\[
P_g(t)=\prod_{c}(1-(-t)^{|c|}),
\]
where the product is over all cycles of $g$, including fixed points.
Then
\[
\chi^{\lambda_j}(g)
=a_1(g)[t^j]\frac{P_g(t)}{(1+t)^2}-[t^{j+1}]P_g(t).
\]
\end{lemma}

\begin{proof}
Let $U$ be the standard module for $S_{n-1}$ and $W=\mathbb C^n$
the permutation module for $S_n$. By the branching rule,
\[
 \Ind_{S_{n-1}}^{S_n}(\bigwedge^j U)
 \cong S^{\lambda_j}\oplus\bigwedge^{j+1} W,
\]
since the two hook summands have shapes $(n-j,1^j)$ and
$(n-j-1,1^{j+1})$. Each fixed point of $g$ contributes
$[t^j]\bigl(P_g(t)/(1+t)^2\bigr)$ to the induced character, with one factor
$1+t$ removed for the chosen point and one for the trivial summand
on the remaining points. The character of $\bigwedge^{j+1}W$ has
value $[t^{j+1}]P_g(t)$. Subtraction gives the formula.
\end{proof}

Let $G=\PGL_2(p)$ in its action of degree $n=p+1$.
We first assume $p\ge11$ and take $\lambda=\lambda_4=(p-4,2,1^3)$.
A nonidentity semisimple element of $G$ is called split if its
two eigenpoints lie on the projective line over $\mathbb F_p$,
and nonsplit otherwise. For a split semisimple element of
order $d>1$, the cycle type is
$(1^2,d^m)$, where $d\mid p-1$ and $m=(p-1)/d$. Write
$Q(t)=(1-(-t)^d)^m$. Lemma~\ref{lem:near-hook-value} gives
\[
\chi^\lambda(1^2,d^m)
=2[t^4]Q(t)-[t^5](1+t)^2Q(t)
=-[t^3]Q(t)-[t^5]Q(t).
\]
Thus this value is $-m$ for $d=3$ or $5$, and zero otherwise.
For a nonsplit semisimple element of order $d>1$, the cycle type is
$(d^m)$, where $d\mid p+1$ and $m=(p+1)/d$. Writing $Q(t)=(1-(-t)^d)^m$ with this value of $m$, its character
value is $-[t^5]Q(t)$, which is $-m$ for $d=5$ and zero otherwise.
A nonidentity unipotent element has type $(p,1)$ and character value $1$.

Since $|G|=p(p^2-1)$, we can estimate the average of $\chi^\lambda$
using the following counts. Only split elements of
order $3$ and elements of order $5$ have negative character values.
There are $p(p+1)/2$ split tori of order $p-1$, one for each
unordered pair of rational points, and $p(p-1)/2$ nonsplit tori of
order $p+1$, one for each conjugate pair of nonrational points over
$\mathbb F_{p^2}$. Each element of order $3$ or $5$ determines its
unique pair of eigenpoints.

Each split torus has two elements of order $3$ when $3\mid p-1$.
Their total contribution to the character sum is therefore either
$0$ or $-|G|/3$. Each relevant torus has four elements of order $5$;
as $5$ divides at most one of $p-1$ and $p+1$, these elements
contribute either $0$ or $-2|G|/5$ in total.
The $p^2-1$ nonidentity unipotent elements all have character value $1$.
At the identity, Lemma~\ref{lem:near-hook-value} gives
\[
\begin{aligned}
\chi^\lambda(1)
&=(p+1)\binom{p-1}{4}-\binom{p+1}{5}\\
&=\frac{(p-5)(p-3)(p-2)(p-1)(p+1)}{30}.
\end{aligned}
\]
Hence
\[
\begin{aligned}
[1_G^{S_{p+1}},\chi^\lambda]
&\ge\frac{\chi^\lambda(1)}{|G|}+\frac1p-\frac13-\frac25\\
&=\frac{(p-1)(p-9)}{30}>0.
\end{aligned}
\]
Since $\chi^\lambda(p,1)=1$, Lemma~\ref{lem:criterion} excludes
every prime $p\ge11$.

We now treat $p=5,7$ using the same lemma.
Define
\[
 A(t)=\frac1{|G|}\sum_{g\in G}P_g(t),\qquad
 B(t)=\frac1{|G|}\sum_{g\in G}\frac{a_1(g)P_g(t)}{(1+t)^2}.
\]
In the second sum, terms with $a_1(g)=0$ are zero and all others are expanded at $t=0$. For $d>1$ dividing $p-1$, there are $p(p+1)\varphi(d)/2$ split elements of order $d$. For $d>1$ dividing $p+1$, there are $p(p-1)\varphi(d)/2$ nonsplit elements of order $d$. This follows by
counting eigenpoint pairs as above, also for involutions. Including
the identity and the $p^2-1$ unipotent elements gives
\[
\begin{array}{c|c|c}
 p&A(t)&B(t)\\ \hline
 5&1+t&1\\
 7&1+t+t^4+t^5&1+t^3+t^4 .
\end{array}
\]
For instance, when $p=7$ the split orders $2,3,6$ have multiplicities
$28,56,56$, and the nonsplit orders $2,4,8$ have multiplicities
$21,42,84$. In both rows $A(t)=1+tB(t)$. Hence
Lemma~\ref{lem:near-hook-value} gives
$[1_G^{S_{p+1}},\chi^{\lambda_j}]=[t^j]B(t)-[t^{j+1}]A(t)=0$
for every $1\le j\le p-2$. The sign character is absent since
$G$ contains a $(p+1)$-cycle. Lemma~\ref{lem:criterion} now gives
both tilings, with multiplicities $|G|/p=24$ and $48$, respectively.

\begin{proof}[Completion of the proof of Theorem~\ref{thm:maximal-final}]
For $n=2$ the trivial subgroup gives no tiling. For $n\ge3$, a maximal
intransitive subgroup is the full stabilizer of a proper nonempty
subset. Equal parts are impossible by maximality, so (a) follows from
Theorem~\ref{thm:young-final}. Part (b) was proved in
Section~\ref{sec:impri-maxi}. For (c), Proposition~\ref{prop:primitive-long}
leaves two cycle types. Theorem~\ref{thm:primitive-full} and
Section~\ref{subsec:one-fixed-point} give precisely the five stated pairs.

Each listed group is primitive and contains a full cycle and an odd
permutation. Any proper overgroup is therefore primitive and does not
contain $A_n$. In degrees $5$, $6$, $8$, and $10$, the list in
\cite[Theorem~1.2(1)]{Jones} contains no proper overgroup of the
displayed groups. Thus each is maximal in its symmetric group.
The formula for $r$ follows from Lemma~\ref{lem:criterion}.
\end{proof}

\end{document}